\documentclass[11pt,a4paper]{article}
\usepackage[T1]{fontenc}
\usepackage{lmodern}
\usepackage[english]{babel}
\usepackage[margin=25mm]{geometry}
\usepackage{amsmath,amssymb,amsthm}
\usepackage[hidelinks,hypertexnames=false]{hyperref}
\newtheorem{thm}{Theorem}[section]
\newtheorem{lemma}[thm]{Lemma}
\newtheorem{cor}[thm]{Corollary}
\theoremstyle{definition}
\newtheorem{example}[thm]{Example}
\newcommand{\R}{\mathbb R}
\newcommand{\Z}{\mathbb Z}
\newcommand{\N}{\mathbb N}
\newcommand{\B}{B_1}
\newcommand{\ZFC}{\mathsf{ZFC}}
\title{Lindel\"of Spaces of Baire-One Functions: Luzin Sets and Independence}
\author{Alexander V. Osipov\thanks{Krasovskii Institute of Mathematics and Mechanics, Ural Federal University, Yekaterinburg, Russia.}
\and Evgenii Reznichenko\thanks{Department of General Topology and Geometry, Mechanics and Mathematics Faculty, M.V. Lomonosov Moscow State University, Leninskie Gory 1, Moscow, 199991, Russia.}}\date{}
\begin{document}
\maketitle
\begin{abstract}
{For a separable metrizable space $X$, let $B_1(X)$ be the space of real-valued Baire-one functions with the topology of pointwise convergence. We show that the existence of an {uncountable separable metrizable space $X$} with Lindel\"of $B_1(X)$ is independent of ZFC. The negative direction follows from Borel's conjecture, since we prove that Lindel\"ofness of $B_1(X)$ implies the Rothberger property of $X$. On the positive side, we show that for every Luzin set $X$ and metrizable $Y$, the space $B_1(X,Y)$ is an $F_{\sigma\delta}$-subset of $Y^X$, and is $K_{\sigma\delta}$ when $Y$ is compact. For dense Luzin sets with no nonempty countable open subsets, we characterize Lindel\"ofness through reflection properties of compact sets of colorings and their countable projections. These properties yield examples under Jensen's diamond and in Cohen extensions for which even $B_1(X)^\omega$ is Lindel\"of.}
\end{abstract}
\noindent\textbf{Keywords:} Baire-one functions, pointwise convergence, Rothberger property, strong measure zero, Luzin sets, Cohen forcing.

\section{Introduction}
{The topology of pointwise convergence connects the properties of a function space with those of its domain. For spaces of Baire-one functions, this connection involves not only the topology of the domain but also its descriptive and set-theoretic properties. We write $\B(X)$ for the space of all real-valued functions on $X$ that are pointwise limits of sequences of continuous functions, equipped with the topology inherited from $\R^X$.}

{The study of the Lindel\"of property of $\B(X)$ goes back to {Pestryakov's work on spaces of Baire functions in 1987 \cite{Pes}.} He asked whether $\B(X)$ can be Lindel\"of when $X$ is an uncountable separable metrizable space. Among the necessary conditions obtained by Pestryakov is that no continuous real-valued image of $X$ contains an uncountable compact subspace; see {\cite[Proposition~3.1(3)]{OR}} for an account of his results. Further developments of his work on cardinal functions are presented in \cite{OsiPes}. More recently, Osipov and Reznichenko \cite{OR} studied realcompactness, normality, and extent of spaces of Baire-one functions in connection with this question.}

{For subsets of the real line, the problem may be expressed as follows:
\begin{equation}\tag{L}\label{eq:L}
\forall X\subseteq\R\quad
\bigl[\B(X)\text{ is Lindel\"of}\ \Longleftrightarrow\ |X|\leq\aleph_0\bigr].
\end{equation}
The implication from right to left is immediate from the second countability of $\R^X$ for countable $X$. {By \cite[Theorem~3.3(1)]{OR}, if $\B(X)$ is Lindel\"of, then $X$ is zero-dimensional. Since every zero-dimensional separable metrizable space embeds in the Cantor set, \eqref{eq:L} is equivalent to the corresponding statement for all separable metrizable spaces. We show that this statement is independent of ZFC.} Our negative result on the existence of uncountable examples rests on Theorem~\ref{t:roth}: for a separable metrizable space $X$, the Lindel\"of property of $\B(X)$ implies the Rothberger property of $X$. Since a Rothberger set of reals has strong measure zero, Borel's conjecture implies \eqref{eq:L}. Laver's consistency result \cite{Lav} therefore gives a model in which there are no uncountable examples on the real line.}

{Luzin sets are natural candidates for counterexamples to \eqref{eq:L}. As observed in \cite[Remark~5.13]{OR}, they satisfy the previously known necessary conditions for the Lindel\"ofness of $\B(X)$, and {their spaces of Baire-one functions are realcompact by \cite[Corollary~4.25]{OR}.} This led Osipov and Reznichenko to ask whether, for an uncountable Luzin set $X$, the space $\B(X)$ can be Lindel\"of, normal, or of countable extent (\cite[Question~5.14]{OR}). We obtain positive answers to all three questions in suitable models, with the stronger conclusion that $\B(X)^\omega$ is Lindel\"of.}

{To construct these examples, we first study Baire-one maps on arbitrary Luzin sets. Theorem~\ref{complex} identifies such maps into a metrizable space with the maps having at most countably many discontinuities and shows that $B_1(X,Y)$ is an $F_{\sigma\delta}$-subset of $Y^X$. When $Y$ is compact, this gives a $K_{\sigma\delta}$ representation and hence the Lindel\"of property. The behavior of bounded functions is thus particularly simple, in contrast with that of unrestricted real-valued functions. The distinction is not merely technical: a $Q$-set without strong measure zero, whose existence is consistent by \cite{JS}, has a compact space of $[0,1]$-valued Baire-one functions but a non-Lindel\"of space of real-valued ones.}

{Theorem~\ref{reduce} reduces the Lindel\"of problem for real-valued Baire-one functions on Luzin sets to the case of integer-valued functions, including finite and countable powers. The discrete range permits a description in terms of colorings of countable dense subsets of the domain. In Theorem~\ref{character} we obtain two equivalent reflection criteria for Lindel\"ofness, formulated using compact sets in a product of copies of the convergent sequence $\omega+1$ and their countable projections. The criteria isolate the part of the argument common to the two set-theoretic constructions: the localization of the exceptional meager sets associated with suitable colorings.}

{We verify the reflection property for the coordinate Cohen reals in a forcing extension and for a Luzin set constructed under Jensen's diamond (Theorems~\ref{cohen} and~\ref{diamond}). In the former case countable supports and absoluteness provide the required colorings; in the latter, diamond predicts the relevant compact projections. Together with the result under Borel's conjecture, these constructions establish the independence of \eqref{eq:L}.}

\section{Preliminaries}
All function spaces carry the topology of pointwise convergence. For a metrizable range $Y$, let $B_1(X,Y)$ consist of pointwise limits of sequences of continuous maps into $Y$ itself. We use the Lebesgue--Hausdorff characterization: for metrizable $X$, a real-valued function is Baire-one if and only if the inverse image of every open set is $F_\sigma$ \cite{Kec}.

A Luzin set is an uncountable subset of $T=\R$ or $2^\omega$ meeting every meager subset of $T$ in a countable set. Such a set is second countable and zero-dimensional: in the real case its complement is dense, since every interval contains an uncountable nowhere dense set. Intervals with endpoints outside $X$ give a clopen base. A \emph{$Q$-set} is a subspace of the real line every subset of which is relatively $F_\sigma$.

A $K_{\sigma\delta}$ representation is a countable intersection of countable unions of compact subsets of an ambient Hausdorff space. We use the standard representation of a $K$-analytic space as a continuous image of a closed subspace of $\omega^\omega\times H$, where $H$ is compact Hausdorff.

\begin{lemma}\label{prod}
If $P\times\omega^\omega$ is Lindel\"of and $A$ is a $K$-analytic space, then $P\times A$ is Lindel\"of. In particular this holds for a $K_{\sigma\delta}$ subset of a compact Hausdorff space.
\end{lemma}
\begin{proof}
Use the representation of a $K$-analytic space as a continuous image of a closed subset $L$ of $\omega^\omega\times H$ with $H$ compact. Then $P\times L$ is closed in the Lindel\"of space $P\times\omega^\omega\times H$. Its continuous image $P\times A$ is Lindel\"of. For the special case $A=\bigcap_n\bigcup_m K_{nm}\subset H$, the representation is explicit:
\[
 L=\{(s,h):h\in K_{n,s(n)}\text{ for every }n<\omega\}.
\]
This is closed and projects onto $A$.
\end{proof}
\section{Lindel\"ofness and the Rothberger property}
A space $X$ has the \emph{Rothberger property} $S_1(\mathcal O,\mathcal O)$ if, for every sequence $(\mathcal U_n)_{n\geq1}$ of open covers of $X$, one can select $U_n\in\mathcal U_n$ for each $n\geq1$ so that $X=\bigcup_{n\geq1}U_n$.

\begin{thm}\label{t:roth}
If $X$ is a separable metrizable space and $\B(X)$ is Lindel\"of, then $X$ has the Rothberger property.
\end{thm}
\begin{proof}
Suppose that $(\mathcal U_n)_{n\geq1}$ witnesses the failure of the Rothberger property. For each $n$, take a locally finite open refinement $\mathcal V_n$ of $\mathcal U_n$ and pass to a countable subcover, retaining the same notation. This is possible because every metrizable space is paracompact and every separable metrizable space is second countable.

Regard $\mathcal V_n$ as a discrete space and adjoin a point $\infty_n$ whose neighborhoods have finite complements. The resulting space $K_n$ is compact (if $\mathcal V_n$ is finite, the added point is isolated).
Put $K=\prod_{n\geq1}K_n$. For each $t\in K$, define $V_n(t)=t_n$ if $t_n\in\mathcal V_n$, and $V_n(t)=\varnothing$ if $t_n=\infty_n$. For every $t\in K$, there exists a point outside $\bigcup_n V_n(t)$: otherwise, replacing each selected set by an element of $\mathcal U_n$ containing it (and making an arbitrary selection if $V_n(t)=\varnothing$) would yield a cover of $X$.

For $x\in X$ and $n\geq1$, put
\[
W(x,n)=\{(f,t)\in\B(X)\times K:
     f(x)<n,\quad x\notin\textstyle\bigcup_{i\leq n}V_i(t)\}.
\]
For fixed $x$ and $i$, only finitely many members of $\mathcal V_i$ contain $x$. Thus the condition $x\notin V_i(t)$ defines an open set, including at $t_i=\infty_i$. Since the evaluation map $f\mapsto f(x)$ is continuous, $W(x,n)$ is open. These sets cover the product: given $(f,t)$, choose a point $x$ missed by the selection determined by $t$, and then choose $n>f(x)$.

Consider any countable subfamily of this cover, and let $D$ be the countable set of points $x$ occurring in its members. Choose $t\in K$ such that $D\subseteq\bigcup_n V_n(t)$: assign a distinct positive integer to each point of $D$ and, at that index, select a member of the corresponding cover containing the point. Define a function on all of $X$ by
\[
 h_t(x)=
 \begin{cases}
 \min\{n\geq1:x\in V_n(t)\},&x\in\bigcup_nV_n(t),\\
 0,&x\notin\bigcup_nV_n(t).
 \end{cases}
\]
The zero level set is closed, whereas the level set corresponding to $k\geq1$ is $V_k(t)\setminus\bigcup_{i<k}V_i(t)$ and is an $F_\sigma$-set. Since the range is countable, the Lebesgue--Hausdorff characterization yields $h_t\in\B(X)$. For $x\in D$, the integer $k=h_t(x)$ is positive. If $n<k$, the inequality $h_t(x)<n$ fails; if $n\geq k$, then $x$ is already covered by one of the first $n$ selected sets. Hence $(h_t,t)$ belongs to none of the chosen sets $W(x,n)$. This open cover contradicts the Lindel\"of property of the product of a Lindel\"of space and a compact space.
\end{proof}

A set $X\subseteq\R$ has \emph{strong measure zero} if, for every sequence $(\varepsilon_n)_{n\geq1}$ of positive real numbers, it can be covered by intervals $I_n$ of length less than $\varepsilon_n$. The Rothberger property implies strong measure zero: at the $n$th step, consider the cover of $X$ by intersections with intervals of length less than $\varepsilon_n$. Borel's conjecture asserts that every strong measure zero set of reals is countable.
\begin{cor}\label{c:bc}
Borel's conjecture implies \eqref{eq:L}. In particular, \eqref{eq:L} holds in the Laver model.
\end{cor}
\begin{proof}
The forward implication follows from Theorem~\ref{t:roth} and Borel's conjecture, while the reverse implication follows from the second countability of $\R^X$ when $X$ is countable. The consistency of Borel's conjecture was established by Laver \cite{Lav}.
\end{proof}

\begin{example}
The implication in Theorem~\ref{t:roth} is not provable in ZFC for bounded functions. Ihoda (Judah) and Shelah \cite{JS} proved the consistency of a $Q$-set $X$ which is not of strong measure zero. For this $X$, every real-valued function is Baire-one by the Lebesgue--Hausdorff characterization. {Clipping continuous approximants to the prescribed interval gives $B_1(X,[0,1])=[0,1]^X$, which is compact. The space of all bounded real-valued Baire-one functions on $X$ is $\bigcup_{n\ge1}[-n,n]^X$, hence $\sigma$-compact. Since $X$ is not Rothberger, Theorem~\ref{t:roth} shows that $B_1(X)$ is not Lindel\"of.}
\end{example}

\section{Baire-one functions on Luzin sets}
\begin{lemma}\label{count}
If $X$ is zero-dimensional and second countable and metrizable, and $Y$ is metrizable, then every map $f:X\to Y$ with countably many discontinuities belongs to $B_1(X,Y)$.
\end{lemma}
\begin{proof}
Fix a compatible metric on $X$ and enumerate the discontinuities (allowing a finite or empty list). For each $n\ge1$, cover $X$ by countably many clopen sets of diameter less than $1/n$ containing at most one of the first $n$ listed points. Successively subtract the preceding finitely many sets and discard empty differences. This gives a clopen partition. Choose a representative in each piece, choosing the listed point if present. The map constant on each piece with value $f$ at its representative is continuous. At a listed point these maps eventually equal $f$; at every other point their values converge to $f$ by continuity and the mesh bound.
\end{proof}

\begin{thm}\label{complex}
If $X$ is a Luzin set and $Y$ is metrizable, then
\[
 B_1(X,Y)=\{f\in Y^X: |D(f)|\le\aleph_0\}\in F_{\sigma\delta}(Y^X),
\]
where $D(f)$ denotes the discontinuity set. If $Y$ is compact, this is a $K_{\sigma\delta}$ subset of the compact cube $Y^X$.
\end{thm}
\begin{proof}
Let $W$ be the union of all countable open subsets of $X$, and put $Z=X\setminus W$. Second countability makes $W$ countable. Every nonempty relatively open subset of $Z$ is uncountable, since otherwise the open subset of $X$ inducing it would be countable. Every nowhere dense subset $E$ of $Z$ is countable: otherwise its ambient closure would have nonempty interior, whose intersection with $Z$ would contradict relative nowhere denseness. Hence $Z$ is Baire. We also need that $\partial_X W$ is countable. The boundary is contained in $Z$. Its closure in $T$ has empty interior: otherwise a nonempty ambient open set contained in that closure would meet $X$ in a nonempty relatively open subset of the boundary, contradicting its nowhere denseness in $X$. Thus $\partial_X W$ is countable by the Luzin property. Only this countability is needed below.

Let $\mathcal V$ be a countable base of nonempty open sets of $Z$ and $\rho$ a metric on $Y$. Consider
\begin{equation}\label{osc}
 \forall U\in\mathcal V\ \forall m\ge1\ \exists V\in\mathcal V:\quad
 V\subset U,\quad \operatorname{diam}_\rho f[V]\le 1/m.
\end{equation}
If $f$ is a pointwise limit of continuous $f_n$, work in $U$ with $\varepsilon=1/(4m)$. The closed sets on which $\rho(f_p,f_q)\le\varepsilon$ for all $p,q\ge N$ cover $U$. By the Baire property one has nonempty interior. There $\rho(f_N,f)\le\varepsilon$; continuity of $f_N$ gives a smaller basic set on which its values are within $\varepsilon$ of one fixed value. The triangle inequality gives (\ref{osc}). Conversely, for each $m$ the union of all basic sets with the indicated diameter bound is dense open in $Z$. Outside the countable union of their nowhere dense complements $f|_Z$ is continuous. Thus
\[
 D(f)\subset D(f|_Z)\cup W\cup\partial_X W
\]
is countable. Lemma~\ref{count} proves the converse. Finally, each diameter bound defines a closed subset of $Y^X$, being the intersection of the closed pairwise inequalities. Formula (\ref{osc}) is a countable intersection of countable unions of these closed sets. In the compact case the closed sets are compact.
\end{proof}

\begin{cor}
For a Luzin set $X$ and a compact metrizable $Y$, every finite or countable power of $B_1(X,Y)$ is $K_{\sigma\delta}$ in its natural compact cube and hence Lindel\"of. The space of bounded real-valued Baire-one functions is Lindel\"of, as is its countable power.
\end{cor}
\begin{proof}
List the countably many conditions of Theorem~\ref{complex} for all components. For bounded functions, use the countable union of the spaces with range in $[-n,n]$. {For the countable power, put $A=B_1(X,[-1,1])$ and $P=\{1,2,\ldots\}^\omega$. Since $P\times\omega^\omega\cong\omega^\omega$ and $A^\omega$ is $K_{\sigma\delta}$ in its compact cube, Lemma~\ref{prod} gives that $P\times A^\omega$ is Lindel\"of. The continuous map $(s,(f_i)_i)\mapsto(s(i)f_i)_i$ takes this product onto the countable power of the space of bounded real-valued Baire-one functions.}
\end{proof}

\subsection{Reduction to integer-valued functions}
\begin{thm}\label{reduce}
For a Luzin set $X$ and $1\le\lambda\le\omega$, the following are equivalent: the Lindel\"of property of $B_1(X,\Z)^\lambda$, of $B_1(X,\R)^\lambda$, and of $B_1(X,[0,1]\times\Z)^\lambda$.
\end{thm}
\begin{proof}
Write $P=B_1(X,\Z)$ and $A=B_1(X,[0,1])$. Choose a countably infinite closed subset $D$ of $X$ (a convergent sequence with its limit suffices). Restriction gives
\[
 P\cong B_1(X\setminus D,\Z)\times\Z^D.
\]
Indeed, on the open complement one retains the prescribed map, and arbitrary values on $D$ can introduce only countably many additional discontinuities. Lemma~\ref{count} and Theorem~\ref{complex} apply; the same argument applies to a countable complement, using Lemma~\ref{count} directly. Thus $P^\lambda\times\omega^\omega\cong P^\lambda$. If $P^\lambda$ is Lindel\"of, Lemma~\ref{prod} gives the Lindel\"of property of $P^\lambda\times A^\lambda$, which is naturally homeomorphic to $B_1(X,[0,1]\times\Z)^\lambda$. The equality for products follows by taking coordinate approximations and using the same sequence index.

The map $(a,p)\mapsto 2a+p$ is a continuous surjection from $A\times P$ onto $B_1(X,\R)$. To see surjectivity, for $f\in B_1(X,\R)$ refine the countable $F_\sigma$ cover $f^{-1}((k,k+2))$, $k\in\Z$, to a disjoint $F_\sigma$ partition $(E_k)$. Enumerate all closed pieces, subtract the finitely many preceding pieces, and regroup by the original index. Define $p=k$ on $E_k$. Each fiber is $F_\sigma$. {Write each $E_k=\bigcup_j C_{kj}$ with $C_{kj}$ closed in $X$. These sets cover the Baire subspace $Z=X\setminus W$ of Theorem~\ref{complex} after restriction to $Z$. Thus every nonempty open subset of $Z$ contains a nonempty open subset of $Z$ contained in some $C_{kj}\cap Z$, on which $p=k$.} Hence the diameter test of that theorem gives $p\in P$. Now $a=(f-p)/2$ takes values in $[0,1]$ and has countably many discontinuities, so $a\in A$. Taking powers proves the next implication. Finally $P^\lambda$ is closed in $B_1(X,\R)^\lambda$, by Theorem~\ref{complex} and the closed integer range condition.
\end{proof}
The same statements hold with $\N$ in place of $\Z$. Also $B_1(X,Y^\omega)\cong B_1(X,Y)^\omega$: for the reverse inclusion use the first $n$ coordinate approximations at step $n$ and fixed values in the remaining coordinates.

\section{A combinatorial characterization of Lindel\"ofness}
Throughout this section, $X$ is a dense Luzin subset of $T=\R$ or $2^\omega$ such that every nonempty relatively open subset of $X$ is uncountable. Fix a countable base $\mathcal V$ of nonempty open sets in $T$. Every relatively nowhere dense subset of $X$ has nowhere dense closure in $T$, by density of $X$, and hence is countable. Thus $X$ is Baire.

\subsection{Admissible colorings}
Fix $1\leq k\leq\omega$ and use $\omega$ with the discrete topology as the range of each component. For a countable dense $D\subseteq X$, call $h:D\to\omega^k$ \emph{admissible} if
\begin{equation}\label{adm}
 \forall i<k\ \forall U\in\mathcal V\ \exists V\in\mathcal V:\quad
 V\subseteq U,\quad h_i|_{D\cap V}\text{ is constant}.
\end{equation}
Put
\[
 G_i(h)=\bigcup\{V\in\mathcal V:h_i|_{D\cap V}\text{ is constant}\},\qquad
 N(h)=\bigcup_{i<k}(T\setminus G_i(h)).
\]
For admissible $h$, the sets $G_i(h)$ are dense open, so $N(h)$ is meager.

\begin{lemma}\label{tr}
Let $D\subseteq X$ be countable and dense. The restriction of any $f\in B_1(X,\omega)^k$ to $D$ is admissible. Every admissible $h$ extends to an element of $B_1(X,\omega)^k$ continuous componentwise outside $D\cup(N(h)\cap X)$. In particular, if $N(h)\cap X\subseteq D$, the extension is continuous componentwise outside $D$.
\end{lemma}
\begin{proof}
Each fiber of each Baire-one component is $F_\sigma$: for continuous discrete-valued maps $u_n\to f_i$ it is $\bigcup_m\bigcap_{n\ge m}u_n^{-1}(j)$ at the value $j$. The Baire theorem on $U\cap X$ gives a nonempty relatively open set on which $f_i$ is constant. A basic ambient $V\subseteq U$ contained in the corresponding ambient open neighborhood establishes \eqref{adm}.

For the converse, retain $h$ on $D$. For each $i$ and $x\in (X\setminus D)\cap G_i(h)$, take the constant value of $h_i$ on $D\cap V$ for any basic $V\ni x$ entering the definition of $G_i(h)$. The value is independent of $V$ by density of $D$ in intersections of two such neighborhoods. Assign value zero to the remaining points outside $D$ for this component. The resulting map $g_i$ is constant on $X\cap V$ for every basic $V$ entering the definition of $G_i(h)$: this holds on $D$ by construction, and off $D$ by independence of the choice. Hence all discontinuities lie in $D\cup (N(h)\cap X)$, which is countable by the Luzin property. Lemma~\ref{count} finishes the proof.
\end{proof}

\subsection{Compact projections}
Put $K=\omega+1$ with its order topology, and $H_k=(K^k)^X$. Regard $B=B_1(X,\omega)^k$ as a subspace of $H_k$ using the natural identification of maps and arrays. For $D\subseteq X$, write $\pi_D:H_k\to (K^k)^D$ for restriction. A club in $[X]^\omega$ is a cofinal family of countably infinite subsets closed under unions of increasing countable sequences; a stationary family meets every club. We use the elementary fact that closure under countably many finite-input rules with countable outputs defines a club: iterate the rules countably many times for cofinality and use finiteness of inputs for closedness. Finite intersections of clubs are clubs, by alternating the cofinal extensions and taking their union.

Consider the following properties of $X$ (with the parameter $k$ fixed).
\begin{description}
\item[$(P_k)$] For every compact $F\subseteq H_k$, if $\pi_D[F]$ contains an admissible map $D\to\omega^k$ for every countable dense $D\subseteq X$, then $F\cap B\ne\varnothing$.
\item[$(R_k)$] For every compact $F\subseteq H_k$, stationarily many countable dense $D\subseteq X$ satisfy the following implication: if $\pi_D[F]$ contains an admissible map $D\to\omega^k$, it contains such a map $h$ with $N(h)\cap X\subseteq D$.
\end{description}

\begin{thm}\label{character}
For $1\le k\le\omega$ the following conditions are equivalent:
\begin{enumerate}
\item $B_1(X,\omega)^k$ is Lindel\"of;
\item $X$ satisfies $(P_k)$;
\item $X$ satisfies $(R_k)$.
\end{enumerate}
If these conditions hold, the stationary family in $(R_k)$ can be replaced by a club.
\end{thm}
\begin{proof}
First assume (1), and fix compact $F\subseteq H_k$. If $f\in F\cap B$, let $E$ be the countable union of the discontinuity sets of its components (Theorem~\ref{complex}). For every countable dense $D$ containing $E$, its trace $h=f|_D$ is admissible and lies in $\pi_D[F]$. At each $x\in X\setminus D$, every component is locally constant relative to $X$, so $x\in G_i(h)$ for every $i<k$. Hence $N(h)\cap X\subseteq D$.

If $F\cap B=\varnothing$, cover $B$ by basic clopen cylinders of $H_k$ disjoint from $F$, and take a countable subcover. Let $S$ be the union of their point supports. For any countable dense $D\supseteq S$, the projection $\pi_D[F]$ contains no admissible map: otherwise such a map would extend by Lemma~\ref{tr} to an element of $B$, which agrees on every support with a member of $F$ and therefore avoids the countable subcover. In both cases all countable sets containing a suitable fixed countable dense set satisfy the implication of $(R_k)$. This proves (3), in the stronger club form.

Assume (3) and suppose that $F$ satisfies the premise of $(P_k)$. Suppose for a contradiction that $F\cap B=\varnothing$. Let $\mathcal U$ consist of all cylinders disjoint from $F$ specified by finitely many exact integer coordinate tests. They cover $B$, since a basic neighborhood of a point of $B$ in $H_k\setminus F$ can be refined to one specifying exact values.

Group the tests of a cylinder by its distinct point indices, fixing an ordering of $X$. A request retains the ordered lists of integer tests and at each position specifies either an exact point or a member of $\mathcal V$ containing the point. A witness is a cylinder of $\mathcal U$ with the same lists and satisfying the positional requirements. For each request admitting a witness, choose one. There are only countably many requests whose exact points lie in a given countable subset of $X$. {For finite $a\subseteq X$, let $\Phi(a)$ be the union of the point supports of the chosen witnesses for requests whose exact points all belong to $a$. Each $\Phi(a)$ is countable. The countable sets $D$ satisfying $\Phi(a)\subseteq D$ for every finite $a\subseteq D$ form a club} $\mathcal C$, by the finite-input observation above.

Use $(R_k)$ to choose a countable dense $D\in\mathcal C$ and an admissible $h\in\pi_D[F]$ with $N(h)\cap X\subseteq D$. Lemma~\ref{tr} gives an extension $g\in B$ continuous componentwise outside $D$. Choose a cylinder of $\mathcal U$ containing $g$. Keep its points from $D$ exact; at each other point choose a basic ambient neighborhood on which all the corresponding finitely many tests hold on $X$, using continuity and the discrete range. This is a realizable request. Its chosen witness is supported on $D$ and still contains $g$. But $g|_D=h$ belongs to $\pi_D[F]$, and no cylinder supported on $D$ and disjoint from $F$ can contain such a trace. This contradiction proves (2).

Finally suppose (2) and let $\mathcal U$ be a cover of $B$ by restrictions of basic open cylinders in $H_k$. We may take the cylinders clopen. Put $F=H_k\setminus\bigcup\mathcal U$, using the ambient cylinders. This compact set misses $B$, so $(P_k)$ gives a countable dense $D$ with no admissible map in $\pi_D[F]$. Every element of $B$ has admissible trace and hence its restriction belongs to $(K^k)^D\setminus\pi_D[F]$. The latter is an open subspace of a compact metrizable space and is covered by countably many clopen basic cylinders disjoint from $\pi_D[F]$. Their inverse images in $H_k$ are compact and disjoint from $F$, and each is covered by finitely many members of $\mathcal U$. Together these finite families cover $B$. Refining an arbitrary cover by basic cylinders establishes (1).
\end{proof}

For use in the next sections, fix the countable clopen base of $K$ consisting of singletons of integers and neighborhoods of $\omega$ with finite complement (together with $K$). A basic clopen cylinder in $H_k$ uses finitely many point and component indices and members of this base. For any compact $F\subseteq H_k$, let $\mathcal E(F)$ be the set of codes of such cylinders disjoint from $F$. Its restriction to codes with point support in $D$ determines $\pi_D[F]$ exactly: the complement of the projection is the union of the corresponding cylinders in $(K^k)^D$, since the projection is closed and the cylinders form a base. Indeed, for each basic clopen cylinder $U$ in $(K^k)^D$, one has $U\cap\pi_D[F]=\varnothing$ if and only if $\pi_D^{-1}(U)\cap F=\varnothing$. Compactness makes $\pi_D[F]$ closed, so every point outside it belongs to such a cylinder.

\section{The Cohen model}
\begin{thm}\label{cohen}
In the extension by $\operatorname{Fn}(\kappa\times\omega,2,{<}\omega)$, for any uncountable ground-model cardinal $\kappa$, the set $X=\{c_\xi:\xi<\kappa\}$ of added reals is Luzin of size $\kappa$ and satisfies $(R_\omega)$. Consequently $B_1(X,\omega)^\omega$ and $B_1(X,\R)^\omega$ are Lindel\"of.
\end{thm}
\begin{proof}
Use the standard base of finite binary cylinders in $2^\omega$, coded in the ground model. Write $V$ for the ground model, $\mathbb P$ for the forcing and $H$ for the generic filter. The support of a condition consists of its finitely many first coordinates. Distinct coordinates yield distinct reals by the density of conditions assigning opposite bits somewhere. The delta-system lemma, followed by thinning to equal assignments on the root, gives ccc; in particular cardinals are preserved.

\emph{Category.} For a ground-model $S\subset\kappa$, the forcing factors as $\mathbb P_S\times\mathbb P_{\kappa\setminus S}$. Every $c_\xi$ with $\xi\notin S$ is Cohen over $V[H|S]$. A meager set in the extension is contained in a countable union of closed nowhere dense sets; their dense open complements can be coded by a sequence of enumerations of basic clopen sets. This code is a real, and by ccc its name can be read using a countable ground-model set of coordinates $S$ (take the union of supports of countable antichains deciding the digits). Density of the coded open sets is absolute, since it is a test on finite binary strings. Every $c_\xi$ outside $S$ avoids the meager hull. Thus $X$ is Luzin.

Partition $\kappa$ into $\kappa$ infinite blocks. For each block and each basic open set, the conditions putting some coordinate in that block into the given open set are dense: a fresh coordinate suffices. Hence each nonempty open set meets $X$ in $\kappa$ points. The same argument shows that the first $\omega$ points are dense. Every relatively nowhere dense subset of $X$ has nowhere dense ambient closure and hence is countable. Since each nonempty open subset is uncountable, $X$ is Baire.

\emph{Verification of $(R_\omega)$.} In the full extension fix compact $F\subseteq H_\omega$ and a club $\mathcal C\subseteq[X]^\omega$. Identify point indices with $\kappa$ and take a name for the family $\mathcal E(F)$ of formal cylinder codes. For each code choose in the ground model a maximal antichain deciding membership in this family. These antichains are countable by ccc.

We also arrange membership in the prescribed club. In the full extension choose, for each finite $a\subseteq\kappa$, a countable set $q(a)$ corresponding to a member of $\mathcal C$ and containing $a$ and all $q(b)$ for proper subsets $b\subsetneq a$. This is possible by induction on $|a|$ and cofinality. Any countably infinite $S$ closed under $q$ corresponds to a member of $\mathcal C$: enumerate $S$ as an increasing union of finite sets $a_n$, and then $S=\bigcup_n q(a_n)$. {Choose in $V$ a single name for a function on $[\kappa]^{<\omega}\times\omega$ whose values at $(a,n)$, as $n$ varies, enumerate $q(a)$ in the given extension. We may take the name to be forced by the top condition to be total with values in $\kappa$, using $0$ as a default value outside a condition in $H$ forcing the required properties. In $V$, for each $(a,n)$ choose a maximal antichain deciding this value.} Each antichain has countably many possible values.

In the ground model start with $S_0=\omega$. Given countable $S_n$, adjoin the supports of all membership antichains for codes supported on $S_n$, and for every finite $a\subseteq S_n$ adjoin all possible ordinal values and the supports of the antichains for the enumeration of $q(a)$. This gives countable $S_{n+1}$. Put $S=\bigcup_n S_n$, $D=\{c_\xi:\xi\in S\}$ and $M=V[H|S]$. Then $D$ is dense and belongs to $\mathcal C$, by the closure under $q$. All membership antichains for codes on $S$ lie in the subforcing on $S$ and are maximal there, since compatibility is unchanged. Their decisions therefore give the restricted family $\mathcal E(F)$ in $M$. By the observation after Theorem~\ref{character}, this is a code in $M$ for the closed projection $\pi_D[F]$ in the countable compact cube, interpreted in the full extension.

The admissible elements of that projection with values in $\omega^\omega$ form a Borel set with code in $M$: exclusion of the value $\omega$ in each coordinate and condition \eqref{adm} are countable Borel tests on the enumerated coordinates. For the constancy condition at a fixed $i,V$, use the union over integer values of the intersections of the corresponding closed equality-to-value tests on $D\cap V$. The projection condition is avoidance of the coded cylinders. If this Borel set is nonempty in the full extension, it has an element $h$ in $M$. Indeed the nonemptiness of a coded Borel subset of a Polish space is absolute: an analytic representation gives a tree on a countable alphabet, and a well-founded tree in $M$ has an ordinal rank function that still precludes an infinite branch in the extension. The countable tests for this particular $h$ remain true in the extension.

Every $G_i(h)$ is a dense open subset of $2^\omega$ coded in $M$. Each $c_\xi$ with $\xi\notin S$ is Cohen over $M$, and belongs to every $G_i(h)$. Hence $N(h)\cap X\subseteq D$. If the Borel set was empty, the implication of $(R_\omega)$ is vacuous. Since $\mathcal C$ was arbitrary, we have proved $(R_\omega)$. The conclusions about Lindel\"ofness follow from Theorems~\ref{character} and~\ref{reduce}.
\end{proof}

\section{Jensen's diamond}
\begin{thm}\label{diamond}
Under $\diamondsuit_{\omega_1}$ there exists a dense Luzin set $X\subseteq\R$ of size $\aleph_1$ satisfying $(R_\omega)$. Consequently $B_1(X,\omega)^\omega$ and $B_1(X,\R)^\omega$ are Lindel\"of.
\end{thm}
\begin{proof}
Fix a diamond sequence $(A_\alpha)_{\alpha<\omega_1}$, with $A_\alpha\subseteq\alpha$, and the rational interval base of $\R$. Use formal point indices in $\omega_1$ and component indices in $\omega$. Let $\mathcal C_\alpha$ be the family of all basic clopen cylinder codes with point support below $\alpha$, for the compact cube with range $K^\omega$. Fix a bijection $b:\mathcal C_{\omega_1}\to\omega_1$. There is a club $C_0$ on which $b[\mathcal C_\alpha]=\alpha$: starting at any countable ordinal, successively enlarge it to include the code numbers of all its finite codes and the indices of all codes decoded from its ordinals. The supremum of the resulting strictly increasing countable sequence is closed in both directions, by finiteness of supports. The same finite-support argument gives closure at increasing limits. Set $\mathcal W_\alpha=\mathcal C_\alpha\cap b^{-1}[A_\alpha]$. For every family $\mathcal E$ of codes, stationarily many $\alpha\in C_0$ satisfy
\begin{equation}\label{prediction}
 \mathcal W_\alpha=\mathcal E\cap\mathcal C_\alpha.
\end{equation}
Indeed apply diamond to $b[\mathcal E]$.

Diamond implies CH \cite{Jech}: regarding each real as a subset of $\omega_1$, a correct prediction at some $\alpha>\omega$ records that real. Enumerate all Borel meager subsets of $\R$ as $(M_\alpha)_{\alpha<\omega_1}$. Choose distinct $x_n$ for $n<\omega$ forming a dense set. Schedule basic intervals $J_\alpha$ for $\omega\le\alpha<\omega_1$ so that each occurs uncountably often.

At stage $\alpha\ge\omega$ put $D_\alpha=\{x_\xi:\xi<\alpha\}$. In $(K^\omega)^{D_\alpha}$, let $F_\alpha$ be the complement of the union of the cylinders coded by $\mathcal W_\alpha$. It is compact. If $F_\alpha$ contains an admissible map $D_\alpha\to\omega^\omega$, choose one $h^\alpha$ using a fixed well-order of the possible arrays of values on $\alpha\times\omega$, and put $N_\alpha=N(h^\alpha)$. Otherwise put $N_\alpha=\varnothing$. Choose
\begin{equation}\label{choice}
 x_\alpha\in J_\alpha\setminus\left(D_\alpha\cup\bigcup_{\beta\le\alpha}M_\beta\cup\bigcup_{\omega\le\beta\le\alpha}N_\beta\right).
\end{equation}
The excluded sets are meager and there are only countably many at stage $\alpha$, so this is possible by the Baire theorem. The choice involves no future points or actual compact subset of the final cube.

The resulting set $X=\{x_\alpha:\alpha<\omega_1\}$ is Luzin, since every $M_\beta$ is avoided from stage $\max(\omega,\beta)$ onwards, and every meager set has a Borel meager hull. It is dense and meets each nonempty open interval uncountably often by the schedule. For every selected trace $h^\alpha$, the choice \eqref{choice} implies $N(h^\alpha)\cap X\subseteq D_\alpha$; in particular it excludes the point $x_\alpha$ itself from $N_\alpha$.

Fix compact $F\subseteq H_\omega$ for this completed $X$. Take $\mathcal E=\mathcal E(F)$ on formal indices. Whenever \eqref{prediction} holds, the observation after Theorem~\ref{character} gives $F_\alpha=\pi_{D_\alpha}[F]$. If the projection contains an admissible map, the recursion has selected one with its exceptional set meeting $X$ only in $D_\alpha$; otherwise the implication of $(R_\omega)$ holds vacuously.

The correct prediction ordinals are stationary. For every club $\mathcal C\subseteq[X]^\omega$, the ordinals $\alpha\ge\omega$ with $D_\alpha\in\mathcal C$ contain a club: the increasing continuous chain of initial segments is cofinal in $[X]^\omega$, and alternating extensions in this chain and in $\mathcal C$, followed by a countable union, gives unboundedness; continuity gives closedness at limit ordinals. Therefore the good $D_\alpha$ meet every club. This is $(R_\omega)$, and the two conclusions follow as before.
\end{proof}

\section{Independence and open problems}
In $L$, diamond holds \cite{Jech}, so Theorem~\ref{diamond} gives the desired example. The Cohen example has size continuum if $\kappa^{\aleph_0}=\kappa$ in the ground model: ccc and the bound on nice names for reals give the upper bound, and the distinct added reals give the lower bound. In particular starting with CH and $\kappa=\aleph_1$ preserves CH. To transfer the example to the real line, delete a countable dense ground-model subset of $2^\omega$; none of the new coordinate reals lies in it. The remainder is homeomorphic to the irrationals. Meagerness transfers between these dense $G_\delta$ subspaces and their ambient spaces, so the resulting image is Luzin. Homeomorphisms of domains induce homeomorphisms of the function spaces.

Countable powers project onto finite powers. Regular Lindel\"of spaces are normal and have countable extent. Thus the examples give positive consistency answers to all three parts of Question~5.14 of \cite{OR}. 

\begin{cor}
{If $\ZFC$ is consistent, then the existence of an uncountable separable metrizable space $X$ for which $B_1(X)$ is Lindel\"of is independent of $\ZFC$. The same holds with $X$ restricted to subsets of $\R$.}
\end{cor}
\begin{proof}
{By the equivalence following \eqref{eq:L}, it suffices to consider subsets of $\R$. Corollary~\ref{c:bc} establishes \eqref{eq:L}} in the Laver model. Theorem~\ref{diamond} in $L$ gives the negation, and Theorem~\ref{cohen} supplies another model of the negation.
\end{proof}

The following questions arise from the results and are not settled by the arguments of this paper.
\begin{enumerate}
\item Does CH imply the existence of an uncountable $X\subseteq\R$ for which $B_1(X)$ is Lindel\"of?
\item Is $B_1(X)$ Lindel\"of for every Luzin set $X$?
\item Does ZFC imply the existence of an uncountable $X\subseteq\R$ with $B_1(X,[0,1])$ Lindel\"of?
\item Characterize the separable metrizable spaces $X$ for which $B_1(X,[0,1])$ is $K_{\sigma\delta}$ in its natural cube.
\item Does Lindel\"ofness of $B_1(X)$ imply Lindel\"ofness of its countable power for separable metrizable $X$?
\end{enumerate}

\end{document}